\documentclass[journal,twoside]{IEEEtran}

\usepackage[T1]{fontenc}
\usepackage{amsmath,amssymb,amsthm,mathtools}
\usepackage{graphicx}
\usepackage{booktabs}
\usepackage{array}
\usepackage{microtype}
\usepackage{xcolor}
\usepackage{cite}
\definecolor{ieeeink}{RGB}{12,61,86}
\usepackage[colorlinks=true,linkcolor=ieeeink,citecolor=ieeeink,urlcolor=ieeeink]{hyperref}

\graphicspath{{figures/}}
\newtheorem{theorem}{Theorem}
\newtheorem{proposition}{Proposition}

\theoremstyle{definition}
\newtheorem{remark}{Remark}

\newcommand{\R}{\mathbb{R}}
\newcommand{\Fcal}{\mathcal{F}}
\newcommand{\Hcal}{\mathcal{H}}
\newcommand{\Pcal}{\mathcal{P}}
\newcommand{\eps}{\varepsilon}
\newcommand{\dd}{\mathrm{d}}
\newcommand{\fk}{\mathsf{K}}
\newcommand{\fm}{\mathsf{M}}
\DeclareMathOperator{\artanh}{artanh}
\DeclareMathOperator{\arsinh}{arsinh}
\DeclareMathOperator{\clip}{clip}

\hypersetup{
  pdftitle={Safe Power-Duration Envelopes and Curve-Schedule Trade-offs for Rebound-Constrained Electro-Thermal Loads},
  pdfauthor={Yuntao Bu},
  pdfsubject={math.OC, eess.SY: Demand response, electro-thermal flexibility, rebound constraints, one-sided approximation},
  pdfkeywords={Demand response, electro-thermal loads, virtual energy storage, rebound effect, power-duration curve, one-sided approximation, joint minimal size}
}

\begin{document}

\title{Safe Power--Duration Envelopes and Curve--Schedule Trade-offs for Rebound-Constrained Electro-Thermal Loads}

\author{Yuntao~Bu%
\thanks{Y.~Bu is with the Tianjin Key Laboratory of Information Sensing and Intelligent Control, School of Automation and Electrical Engineering, Tianjin University of Technology and Education, Tianjin 300222, China (e-mail: \href{mailto:ytbu@tute.edu.cn}{ytbu@tute.edu.cn}; \href{mailto:ytbu@tju.edu.cn}{ytbu@tju.edu.cn}).}}

\markboth{Preprint (arXiv: math.OC / eess.SY)}%
{Bu: Safe Power--Duration Envelopes and Curve--Schedule Trade-offs for Electro-Thermal Loads}

\maketitle

\begin{abstract}
Aggregated heat pumps and building thermal inertia provide substantial peak-shaving flexibility to distribution grids, yet post-event thermal recovery (rebound) must share limited distribution transformer headroom. When a grid operator queries feasible constant power reductions across continuous service durations, compact low-dimensional representations must satisfy two simultaneous requirements: the advertised power--duration curve must be \emph{one-sided safe} (never overstating capability) and \emph{disaggregation-consistent} (realizable by a finite set of pre-planned station recovery schedules). Building on our companion mathematical study of lossless flexible-load curves, this paper develops an electro-thermal flexibility framework that explicitly accounts for first-order thermal dissipation and shared transformer rebound limits. First, we show via a two-station pairing counterexample that lumped virtual energy storage parameters systematically fail under shared rebound bottlenecks. Second, for homogeneous thermal decay rates, we introduce a thermal-dissipation time coordinate $w_\alpha(s)=\alpha/(1-e^{-\alpha s})$ under which the power--duration boundary is locally concave, yielding safe chord lower bounds and closed-form feasible trajectory disaggregation without re-optimization. Third, we prove that heterogeneous thermal time constants competing for shared recovery capacity induce optimal handover shifts that bend the boundary into local convexity, causing standard chord interpolation to overstate feasible power. Fourth, we establish the exact joint trade-off between external curve segments $k$ and internal pre-planned schedules $m$ under a common under-reporting tolerance $\eps$: at fixed $k$, the required schedule count diverges logarithmically as $\fm_k(e_k+\Delta)=C\log(P_0/\Delta)+O(1)$; as $\eps\downarrow 0$ with $k=\fk(\eps)+r$, enforcing strictly minimal segments incurs a logarithmic schedule penalty $\fm_{\fk+r}(\eps)/\mu(\eps)\asymp 1+\log(\fk/r)$, whereas prioritizing minimal schedules $\mu(\eps)$ requires only $K_\mu=\mu+O(1)$ segments. Certified numerical studies on two-zone heat-pump stations and discrete 1--15~min control clocks quantify these effects and highlight actionable guidelines for grid--aggregator interface design.
\end{abstract}


\section{Introduction}
\label{sec:intro}

\IEEEPARstart{E}{lectrification} of space heating via heat pumps and district heating stations couples distribution network operation closely with building thermal dynamics. Because building envelopes and thermal storage buffers store heat over tens of minutes to hours, electro-thermal loads can temporarily curtail electric power during feeder or transformer peaks without violating indoor comfort bounds~\cite{georges2017,elsaadany2026}. To integrate thousands of distributed thermal devices into distribution grid dispatch without exposing full device-level models, aggregators commonly report low-dimensional flexibility envelopes---such as generalized battery (virtual energy storage) parameters~\cite{muller2017,evans2020} or power--duration curves~\cite{plaum2024,elsaadany2026}.

Despite rapid progress in flexibility aggregation, three practical bottlenecks remain unresolved when electro-thermal loads participate in peak-shaving services over continuous duration windows $T\in[T_-,T_+]$:

\begin{enumerate}
\item \emph{Shared rebound bottlenecks and pairing loss:} After a curtailment event ends, every curtailed heating zone must restore its thermal state before a comfort or scheduling deadline, creating a post-event load rebound (payback)~\cite{georges2017,evans2022}. Because this recovery power shares the remaining capacity $R$ of the local distribution transformer, aggregate capability depends critically on how power ratings and recovery deadlines are \emph{paired} across zones. Retaining only aggregate power, total thermal energy, and marginal deadline distributions can produce irreducible reporting errors.
\item \emph{One-sided safety and trajectory disaggregation:} Standard two-sided ($L_2$ or regression) approximations of flexibility boundaries risk overstating deliverable power at intermediate durations, leading to feeder overloads or comfort violations upon dispatch. Moreover, even a mathematically valid lower bound on the external power--duration curve is operationally useless unless the station can map any accepted request $(T,p)$ back to an executable internal heat-pump trajectory without solving a fresh optimization problem on the fly~\cite{muller2017,davoudi2025}.
\item \emph{Unrecognized conflict between external curve complexity and internal schedule complexity:} Distribution system operators (DSOs) favor concise piecewise-affine offers with as few segments $k$ as possible to keep upper-level dispatch tractable. Conversely, heating station operators prefer to pre-plan, verify, and store only a small finite library of $m$ recovery schedules (resembling finite-adaptability robust control~\cite{kurtz2026}). Existing literature treats boundary approximation~\cite{gavrilovic1975,rote1992} and finite policy selection separately, leaving open whether minimal $k$ and minimal $m$ can be achieved simultaneously.
\end{enumerate}

In our companion mathematical preprint~\cite{bu2026}, we analyzed lossless, job-based flexible loads and showed that within a fixed calendar interval starting at $\tau$, the exact power--duration curve is concave in reciprocal duration $1/(T-\tau)$, establishing sharp one-sided minimax approximation orders ($O(k^{-2})$ for divisible vs.\ $\Theta(k^{-1})$ for non-preemptive loads). However, real electro-thermal systems exhibit exponential heat dissipation, heterogeneous zone time constants, shared transformer rebound caps, and finite pre-planned recovery switching rules that fall outside lossless job models.

This paper bridges that gap by embedding one-sided envelope geometry and joint complexity theory directly into rebound-constrained electro-thermal systems. Our main contributions are fourfold:
\begin{itemize}
\item \textbf{Physical modeling and rebound-pairing distortion (Section~\ref{sec:model}):} We formulate the transformer-metered power--duration boundary $P^*(T,R)$ for multi-zone electro-thermal loads under shared rebound limits and demonstrate via an elementary two-station counterexample why lumped virtual storage parameters fail.
\item \textbf{Thermal-dissipation coordinate and safe disaggregation (Section~\ref{sec:concavity}):} For homogeneous first-order thermal decay $\alpha$, we introduce the coordinate $w_\alpha(s)=\alpha/(1-e^{-\alpha s})$, prove local concavity under shared rebound caps, and derive a closed-form convex trajectory-blending rule that disaggregates any chord offer into a strictly feasible heat-pump schedule.
\item \textbf{Rebound competition and local convexity (Section~\ref{sec:concavity}-C):} For heterogeneous zones with distinct decay rates, we prove a duration-independent optimal recovery ordering and show analytically that shifting handover times bend $P^*$ into local convexity, causing chord interpolation to \emph{overstate} feasible power.
\item \textbf{Joint curve--schedule minimal size laws (Section~\ref{sec:joint}):} Under a unified one-sided tolerance $\eps$, we prove an exact pointwise budget identity on convex boundaries (Theorem~\ref{thm:pointwise}), an exact closed-form quadratic benchmark (Theorem~\ref{thm:quad}), a fixed-$k$ critical logarithmic divergence law $\fm_k(e_k+\Delta)=C\log(P_0/\Delta)+O(1)$ (Theorem~\ref{thm:critical}), and an asymmetric precision-scaling law showing $\fm_{\fk+r}(\eps)/\mu(\eps)\asymp 1+\log(\fk/r)$ versus $K_\mu(\eps)=\mu(\eps)+O(1)$ (Theorem~\ref{thm:scaling}).
\end{itemize}

All numerical examples in Section~\ref{sec:cases} are verified using certified interval arithmetic and independent thermal trajectory replays, yielding concrete guidelines for DSO--aggregator interface design.

\section{Electro-Thermal Flexibility Model and Rebound Pairing}
\label{sec:model}

\subsection{Transformer-Metered Electro-Thermal Formulation}
Consider an aggregated heating station (e.g., a district substation or building cluster with heat pumps and thermal inertia) metered at the low-voltage side of a distribution transformer. Fix a demand response start time $t=0$, initial thermal states, and a feasible baseline electric power trajectory $P_{\mathrm{base}}(t)$. Before dispatch, the DSO selects a sustained curtailment duration $T\in[T_-,T_+]$ and requests a constant electric power reduction of at least $p\ge 0$ throughout $[0,T)$ (over-curtailment is permitted).

Post-event thermal recovery is allowed to begin at time $b$, where either $b=T$ (immediate recovery upon curtailment end) or $b\ge T_+$ is fixed (recovery blocked across the entire system peak window, with electric demand capped at baseline on $[T,b)$). During recovery, the aggregate electric power increase above baseline across all $n$ heating zones cannot exceed the transformer rebound headroom $R>0$. Zone $i\in\{1,\dots,n\}$ must restore its thermal state by deadline $d_i>b$.

Let $x_i(t)$ denote the equivalent electric energy deficit of zone $i$ relative to its baseline thermal trajectory (converted via its response-period coefficient of performance, COP), bounded by comfort limit $0\le x_i(t)\le C_i$. Denote by $u_i(t)\ge 0$ the curtailment power on $[0,T)$ and $r_i(t)\ge 0$ the recovery power above baseline on $[b,d_i]$, both zero outside their respective intervals. Under first-order building thermal dynamics with decay rate $\alpha_i=1/\tau_{c,i}>0$ (inverse thermal time constant) and recovery-to-response COP ratio $\eta_i>0$, the thermal deficit evolves as
\begin{equation}\label{eq:ode}
  \dot{x}_i(t) = -\alpha_i x_i(t) + u_i(t) - \eta_i r_i(t), \qquad 0\le x_i(t)\le C_i,
\end{equation}
subject to per-zone curtailment limits $0\le u_i(t)\le \bar{p}_i$, shared rebound headroom $\sum_{i=1}^n r_i(t)\le R$, and terminal restoration $x_i(d_i)=0$ from $x_i(0)=0$. Let $\Fcal(T,p,R)$ denote the set of all physically feasible state-control trajectories satisfying $\sum_{i=1}^n u_i(t)\ge p$ on $[0,T)$. The exact external power--duration boundary is the projection
\begin{equation}\label{eq:boundary}
  P^*(T,R) = \sup\bigl\{p\ge 0 \mid \Fcal(T,p,R)\neq\emptyset\bigr\}.
\end{equation}
When curtailment trajectories may be truncated or continued at shorter durations while keeping deadlines fixed, $P^*(T,R)$ is nonincreasing in $T$ and nondecreasing in $R$.

For a constant per-zone curtailment $u_i(t)=p_i$ on $[0,T)$ and baseline operation on $[T,b)$, integrating~\eqref{eq:ode} from $x_i(0)=0$ to $x_i(d_i)=0$ yields the weighted thermal-balance identity
\begin{align}\label{eq:balance}
  p_i Q_{\alpha_i}(T) &= \eta_i \int_b^{d_i} e^{\alpha_i t} r_i(t)\,\dd t, \nonumber\\
  Q_{\alpha}(T) &\triangleq \int_0^T e^{\alpha t}\,\dd t = \frac{e^{\alpha T}-1}{\alpha}.
\end{align}
Here $p_i Q_{\alpha_i}(T)$ is the discounted deficit created during curtailment and the right-hand side is the weighted thermal energy restored during recovery.

\subsection{Why Lumped Virtual Storage Fails: Rebound Pairing}
\label{sec:pairing}
Before developing low-dimensional envelopes, we highlight a structural failure mode of lumped virtual energy storage models under shared rebound caps. Consider two heating stations, Station~A and Station~B, each containing two continuously modulatable heat-pump groups rated at $2\text{ kW}$ and $1\text{ kW}$ for $T=1\text{ h}$ curtailment (neglecting heat loss, $\alpha_i\to 0$, $\eta_i=1$), sharing a transformer rebound limit $R=1.5\text{ kW}$. In both stations, one group must recover within $1\text{ h}$ ($d=2\text{ h}$) and the other within $2\text{ h}$ ($d=3\text{ h}$):
\begin{itemize}
\item \textbf{Station~A:} The $1\text{ kW}$ group has the $1\text{ h}$ deadline, and the $2\text{ kW}$ group has the $2\text{ h}$ deadline. In the first recovery hour, $1.0\text{ kW}$ restores the $1\text{ kW}$ group and $0.5\text{ kW}$ starts restoring the $2\text{ kW}$ group; the remaining $1.5\text{ kW}\cdot\text{h}$ is restored in hour~2. Hence $P_{\mathrm{A}}^*(1\text{ h},1.5\text{ kW})=3.0\text{ kW}$.
\item \textbf{Station~B:} The $2\text{ kW}$ group has the $1\text{ h}$ deadline, and the $1\text{ kW}$ group has the $2\text{ h}$ deadline. During the first recovery hour, the $2\text{ kW}$ group can recover at most $1.5\text{ kW}\cdot\text{h}$, capping its curtailment at $1.5\text{ kW}$. Total capability drops to $P_{\mathrm{B}}^*(1\text{ h},1.5\text{ kW})=2.5\text{ kW}$.
\end{itemize}

\begin{figure}[!t]
\centering
\includegraphics[width=\columnwidth]{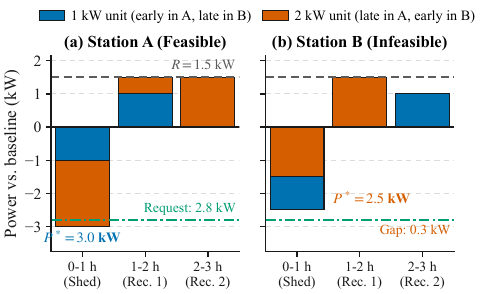}
\caption{Motivating rebound-pairing example ($T=1\text{ h}$, $R=1.5\text{ kW}$). Stations~A and~B have identical aggregate curtailment power ($3\text{ kW}$), identical thermal energy capacity ($3\text{ kW}\cdot\text{h}$), and identical marginal deadline distributions ($1\text{ h}$ and $2\text{ h}$), yet a $2.8\text{ kW}$ request is feasible for Station~A ($P^*=3.0\text{ kW}$) and infeasible for Station~B ($P^*=2.5\text{ kW}$).}
\label{fig:pairing}
\end{figure}

As illustrated in Fig.~\ref{fig:pairing}, Stations~A and~B share identical aggregate power, total energy capacity, and marginal deadline histograms, yet a $2.8\text{ kW}$ request succeeds at Station~A and fails at Station~B. Any lumped summary $q$ that discards the pairing between zone power ratings and recovery deadlines forces a worst-case conservative loss of at least
\[
  \Delta(q;T,R) = \sup_{\xi\in\mathcal{A}(q)} P_\xi^*(T,R) - \inf_{\xi\in\mathcal{A}(q)} P_\xi^*(T,R) = 0.5\text{ kW},
\]
regardless of how finely the duration axis is partitioned. Accurate one-sided aggregation therefore requires preserving the pairing geometry of rebound-constrained zones.

\section{Thermal-Dissipation Coordinate, Local Concavity, and Safe Disaggregation}
\label{sec:concavity}

\subsection{Generalized Coordinate and Local Concavity}
Consider first a station whose zones share a common thermal decay rate $\alpha>0$ and COP ratio $\eta>0$, with response ending at $T=\tau+s$ ($s>0$) inside a calendar interval starting at event time $\tau$ (where baseline, comfort bounds, and device availability are stationary). Under unit constant curtailment over duration $s$, the accumulated thermal deficit at time $s$ is $L_\alpha(s)\triangleq \int_0^s e^{-\alpha t}\,\dd t=(1-e^{-\alpha s})/\alpha$. Taking its reciprocal defines the \emph{thermal-dissipation time coordinate}:
\begin{equation}\label{eq:coord}
  w_\alpha(s) \triangleq \frac{1}{L_\alpha(s)} = \frac{\alpha}{1-e^{-\alpha s}} = \alpha + \frac{1}{Q_\alpha(s)}.
\end{equation}
Physically, $w_\alpha(s)$ has units of $\text{time}^{-1}$ and represents the sustainable curtailment power per unit of equivalent thermal storage capacity. As $\alpha\to 0$ (lossless limit), $w_\alpha(s)\to 1/s$, recovering the reciprocal-time coordinate of~\cite{bu2026}; for $s\ll \tau_c=1/\alpha$, $w_\alpha(s)=1/s+\alpha/2+O(\alpha^2 s)$; for $s\gg\tau_c$, $w_\alpha(s)\to\alpha$.

\begin{proposition}[Local Concavity Under Homogeneous Decay]
\label{prop:concave}
Suppose all zones share decay rate $\alpha>0$ and COP ratio $\eta>0$, with continuous rebound allocation subject only to the common cap $R$. Let $v_i(T)=\min\{\bar{p}_i,\, C_i w_\alpha(T)\}$ and $W(d)=\eta R[Q_\alpha(d)-Q_\alpha(b)]$. Then the exact boundary~\eqref{eq:boundary} satisfies
\begin{equation}\label{eq:edf}
  P^*(T,R) = \min_{d\in\{b,d_1,\dots,d_n\}} \left\{ \frac{W(d)}{Q_\alpha(T)} + \sum_{d_i>d} v_i(T) \right\}.
\end{equation}
Under both fixed recovery start ($b$ constant) and immediate recovery ($b=T$), $P^*(T,R)$ is a nondecreasing concave function of $w=w_\alpha(T)$.
\end{proposition}

\begin{IEEEproof}
By~\eqref{eq:balance}, for any threshold deadline $d$, all zones with $d_i\le d$ must recover within $[b,d]$, receiving total weighted energy at most $W(d)$, which supports aggregate curtailment at most $W(d)/Q_\alpha(T)$. Remaining zones with $d_i>d$ contribute at most $\sum_{d_i>d} v_i(T)$. Earliest-deadline-first (EDF) recovery attains the minimum over all $d\in\{b,d_1,\dots,d_n\}$, proving~\eqref{eq:edf}. Writing $1/Q_\alpha(T)=w-\alpha$, we have $W(d)/Q_\alpha(T)=\eta R Q_\alpha(d)(w-\alpha)-\eta R Q_\alpha(b)(w-\alpha)$ when $b$ is fixed (affine in $w$), and $\eta R Q_\alpha(d)(w-\alpha)-\eta R$ when $b=T$ (also affine in $w$). Each $v_i(T)=\min\{\bar{p}_i,C_i w\}$ is concave in $w$. Because the pointwise minimum of concave functions is concave, $P^*$ is concave and nondecreasing in $w$.
\end{IEEEproof}

An immediate engineering consequence of Proposition~\ref{prop:concave} is that in the $w_\alpha$-coordinate, \emph{any chord connecting two verified boundary points lies strictly below $P^*$}, guaranteeing zero overstatement across the entire intervening duration range.

\subsection{Closed-Form Feasible Trajectory Disaggregation}
A chord lower bound is operationally useful only if intermediate requests can be disaggregated into feasible heat-pump trajectories. Consider an event interval of length $D$ where two verified endpoint schedules $j\in\{1,2\}$ deliver curtailments $p_1\ge p_2$ for local durations $0<s_1<s_2<D$, using constant control inputs $A_j$ during curtailment $[0,s_j)$ and $B_j$ during the remainder $[s_j,D)$, plus full-interval controls on other intervals.

\begin{proposition}[Explicit Safe Trajectory Blending]
\label{prop:blend}
For any intermediate duration $s\in(s_1,s_2)$ under homogeneous decay $\alpha>0$, define the chord weight $\lambda\in(0,1)$ and weighted-energy weight $\theta\in[\lambda,1)$ by
\begin{equation}\label{eq:weights}
  w_\alpha(s) = \lambda w_\alpha(s_1) + (1-\lambda) w_\alpha(s_2),
  \qquad \theta = \lambda \frac{Q_\alpha(s)}{Q_\alpha(s_1)}.
\end{equation}
Construct the intermediate schedule on $[0,D)$ using
\begin{align}\label{eq:blend}
  A &= \lambda A_1 + (1-\lambda) A_2, \nonumber\\
  B &= \frac{\theta L_\alpha(D-s_1) B_1 + (1-\theta) L_\alpha(D-s_2) B_2}{L_\alpha(D-s)},
\end{align}
and blend all other full-interval controls with weights $(\theta,1-\theta)$. Then the blended trajectory satisfies power bounds, terminal thermal restoration, and comfort bounds throughout $[0,D)$ while delivering curtailment at least $\lambda p_1+(1-\lambda)p_2$.
\end{proposition}

\begin{IEEEproof}
Because $w_\alpha(s)=\alpha+1/Q_\alpha(s)$,~\eqref{eq:weights} implies $1/Q_\alpha(s)=\lambda/Q_\alpha(s_1)+(1-\lambda)/Q_\alpha(s_2)$, hence $\theta+(1-\lambda)Q_\alpha(s)/Q_\alpha(s_2)=1$ and $\theta\ge\lambda$ since $s>s_1$. Direct integration of~\eqref{eq:ode} shows that the thermal deficit at $t=s$ is a convex combination of endpoint deficits at $s_1,s_2$ with weights $(\lambda L_\alpha(s)/L_\alpha(s_1),\,1-\lambda L_\alpha(s)/L_\alpha(s_1))$, and at $t=D$ with weights $(\theta,1-\theta)$. Since $A$ and $B$ are convex combinations of feasible controls (note $\theta L_\alpha(D-s_1)+(1-\theta)L_\alpha(D-s_2)=L_\alpha(D-s)$), monotonicity of first-order relaxation toward steady state guarantees indoor comfort compliance throughout both sub-intervals, while all subsequent intervals inherit convex feasibility via $(\theta,1-\theta)$.
\end{IEEEproof}

Proposition~\ref{prop:blend} closes the aggregation--disaggregation loop on concave segments: once endpoint trajectories are verified, any intermediate chord offer is disaggregated in $O(1)$ arithmetic operations.

\subsection{Heterogeneous Thermal Rates and Local Convexity}
Real distribution feeders serve mixed building stocks with distinct thermal decay rates $0<\alpha_1<\dots<\alpha_n$ sharing the same transformer rebound cap $R$ over $[b,H]$ (assuming common deadline $H$ and non-binding per-zone caps). Represent a pre-planned recovery schedule by measurable allocation fractions $v_i(t)\ge 0$, $\sum_{i=1}^n v_i(t)\le 1$ on $[b,H]$, scaled proportionally to the requested curtailment $p\le P_v(T)$. By~\eqref{eq:balance}, the maximum reduction supported by schedule $v$ is
\begin{equation}\label{eq:Pv}
  P_v(T) = R \sum_{i=1}^n \frac{\eta_i}{Q_{\alpha_i}(T)} \int_b^H e^{\alpha_i t} v_i(t)\,\dd t.
\end{equation}

\begin{proposition}[Duration-Independent Ordered Recovery]
\label{prop:order}
For any recovery allocation $v$, there exists a sequential allocation that assigns full rebound capacity $R$ to zones in increasing order of decay rate $\alpha_1<\dots<\alpha_n$ (each occupying at most one contiguous sub-interval of $[b,H]$) such that every zone's weighted integral $\int_b^H e^{\alpha_i t} v_i(t)\,\dd t$ is nondecreasing. Consequently, optimal schedules and minimal pre-planned schedule counts can be restricted without loss of generality to ordered handover schedules.
\end{proposition}

\begin{IEEEproof}
Fill any idle headroom arbitrarily. Using measure $\dd\mu_1=e^{\alpha_1 t}\,\dd t$, select an initial prefix $J=[b,\sigma_1]$ with $\mu_1(J)=\int_b^H v_1\,\dd\mu_1$. Moving all of zone~1 into $J$ displaces mass $\int_J(1-v_1)\,\dd\mu_1=\int_{J^c}v_1\,\dd\mu_1$ of faster zones ($i>1$) to strictly later times in $J^c$. Because the Radon--Nikodym derivative $e^{(\alpha_i-\alpha_1)t}$ is strictly increasing in $t$, moving faster zones later never decreases their weighted integrals. Iterating on $J^c$ for $i=2,\dots,n$ completes the rearrangement independently of $T$.
\end{IEEEproof}

Now specialize to two zones with decay rates $\alpha$ (slow) and $q\alpha$ ($q>1$, fast), COP ratios $s=\eta_{\mathrm{s}}$ and $f=\eta_{\mathrm{f}}$, fixed recovery window $[b,H]$, and fast-zone coordinate $z=(e^{q\alpha T}-1)^{-1}$. Let $g(z)=(e^{\alpha T}-1)^{-1}$, $A=e^{\alpha b}$, $D=e^{\alpha H}$, and parameterize the handover time $\sigma\in[b,H]$ by $y=e^{\alpha\sigma}\in[A,D]$. By Proposition~\ref{prop:order},
\begin{equation}\label{eq:twozone}
  P_y(z) = R\bigl[s(y-A)g(z) + f(D^q-y^q)z\bigr],
\end{equation}
and the exact boundary is $F(z)=P_{y_*(z)}(z)$ with optimal handover
\begin{equation}\label{eq:ystar}
  y_*(z) = \clip_{[A,D]}\!\left[\left(\frac{s\,g(z)}{q f z}\right)^{\!1/(q-1)}\right].
\end{equation}
For fixed $y>A$, $P_y''(z)=Rs(y-A)g''(z)<0$ (strictly concave in $z$ because $r_\lambda(T)=(e^{\lambda T}-1)^{-1}$ satisfies $r_\lambda''/r_\lambda'=-\lambda\coth(\lambda T/2)$ and $u\coth u$ is increasing). Yet along the interior optimal handover $y_*(z)\in(A,D)$, differentiating the envelope yields
\begin{equation}\label{eq:Fpp}
  \frac{F''(z)}{Rs} = \underbrace{(y_*-A)g''(z)}_{<0\text{ (fixed schedule)}}
  + \underbrace{\frac{y_*}{(q-1)g(z)}\left(g'(z)-\frac{g(z)}{z}\right)^{\!2}}_{>0\text{ (handover shift)}}.
\end{equation}

\begin{proposition}[Rebound-Induced Local Convexity]
\label{prop:convexity}
Whenever the unclipped handover in~\eqref{eq:ystar} crosses $A$ from below as $T$ increases across $[T_-,T_+]$, there exists a nonempty duration sub-interval on which $F''(z)>0$ (strictly convex) while every fixed optimal schedule remains strictly concave ($P_{y}''(z)<0$). In particular, for $q=2$, the interior branch is strictly convex if and only if $s/f < 2A$.
\end{proposition}

\begin{IEEEproof}
As $y_*(z)\downarrow A$, the negative term $(y_*-A)g''(z)\to 0$ while the positive shift term in~\eqref{eq:Fpp} has a strictly positive limit since $g/z$ is strictly increasing in $T$. For $q=2$, $g(z)=z+\sqrt{z(z+1)}$ and $g^2/z=2g+1$, so completing the square gives $F(z)=R[fD^2z-(sA-s^2/(2f))g(z)+s^2/(4f)]$; since $g''<0$, $F''>0\iff sA-s^2/(2f)>0\iff s/f<2A$.
\end{IEEEproof}

Proposition~\ref{prop:convexity} reveals an important operational pitfall: \emph{rebound competition between heterogeneous zones can flip the boundary curvature from concave to convex}, causing chords between verified durations to \emph{overstate} deliverable power.

\section{Joint Minimal Size: Curve Segments vs.\ Pre-Planned Schedules}
\label{sec:joint}

When $F(x)$ is locally convex while each fixed pre-planned schedule $f(x,y)$ is locally concave, DSO curve compression and station schedule compression pull in opposite directions. We now formalize and quantify this fundamental trade-off.

\subsection{Problem Formulation and Pointwise Budget Identity}
Fix a pre-specified thermal time coordinate $x\in X=[l,r]$ and a compact metric space $Y$ of pre-planned station schedules. Let $f(x,y)\ge 0$ be continuous, denoting the maximum curtailment executable at coordinate $x$ under schedule $y\in Y$. Define the exact boundary $F(x)=\max_{y\in Y}f(x,y)$, the capability of a finite schedule library $S\subset Y$ as $U_S(x)=\max_{y\in S}f(x,y)$, and the schedule-discretization loss $R_S(x)=F(x)-U_S(x)$.

Let $\Hcal_k$ be the class of free-knot piecewise-affine curves on $X$ with at most $k$ pieces. Under the one-sided safety constraint $0\le h\le U_S$, define the standalone curve error $e_k$, standalone schedule error $d_m$, and joint error $e_{k,m}$:
\begin{align}
  e_k &= \min_{h\in\Hcal_k,\,0\le h\le F}\|F-h\|_\infty, \qquad
  d_m = \min_{1\le|S|\le m}\|R_S\|_\infty, \nonumber\\
  e_{k,m} &= \min_{\substack{1\le|S|\le m,\,h\in\Hcal_k\\0\le h\le U_S}}\|F-h\|_\infty. \label{eq:ekm}
\end{align}
Notice that schedules in $S$ may switch freely inside any curve segment and may be reused across multiple segments. Given a common under-reporting tolerance $\eps>0$, define the standalone minimal segment count $\fk(\eps)=\min\{k:e_k\le\eps\}$, standalone minimal schedule count $\mu(\eps)=\min\{m:d_m\le\eps\}$, minimal schedules given at most $k$ segments $\fm_k(\eps)=\min\{m:e_{k,m}\le\eps\}$, and minimal segments given at most $\mu(\eps)$ schedules $K_\mu(\eps)=\min\{k:e_{k,\mu(\eps)}\le\eps\}$. The two standalone minima are simultaneously attainable if and only if $\fm_{\fk(\eps)}(\eps)=\mu(\eps)$.

For any interval $[a,b]\subset X$, denote the endpoint chord interpolation of a function $v$ by $C_{ab}v(x)=\frac{b-x}{b-a}v(a)+\frac{x-a}{b-a}v(b)$, and for a partition $\Pcal$ of $X$, let $C_\Pcal F$ be the piecewise chord interpolant and $D_\Pcal(x)=C_\Pcal F(x)-F(x)$ be the chord excess.

\begin{theorem}[Pointwise Budget Identity on Convex Boundaries]
\label{thm:pointwise}
Assume $F$ is convex on $X$. For any $k,m\ge 1$, if the right-hand side below does not exceed $\min_X F$, then
\begin{equation}\label{eq:pointwise}
  e_{k,m} = \min_{\#\Pcal\le k,\, 1\le |S|\le m}\ \max_{x\in X}\bigl\{ D_\Pcal(x) + R_S(x) \bigr\}.
\end{equation}
More generally, for any $\eps\le\min_X F$, $(k,m)$ is jointly feasible at tolerance $\eps$ if and only if there exist $\Pcal$ ($\#\Pcal\le k$) and $S$ ($|S|\le m$) such that $D_\Pcal(x)+R_S(x)\le\eps$ for all $x\in X$.
\end{theorem}

\begin{IEEEproof}
On any segment $[a,b]$ of a feasible $h\in\Hcal_k$ with $F-\eps\le h\le U_S$, endpoint lower bounds $h(a)\ge F(a)-\eps$ and $h(b)\ge F(b)-\eps$ force $h(x)\ge C_{ab}F(x)-\eps$ by affinity. Combining with $h(x)\le U_S(x)=F(x)-R_S(x)$ yields $D_{ab}(x)+R_S(x)\le\eps$. Conversely, if $D_\Pcal+R_S\le\eps\le\min_X F$, setting $h=C_\Pcal F-\eps$ gives $0\le F-\eps\le h$ (by convexity of $F$, $C_\Pcal F\ge F$) and $h\le U_S$, proving~\eqref{eq:pointwise}.
\end{IEEEproof}

Theorem~\ref{thm:pointwise} exposes the core coupling mechanism: on a convex boundary, \emph{chord overstatement $D_\Pcal(x)$ and pre-planned schedule loss $R_S(x)$ must share the tolerance $\eps$ pointwise}. Where a segment's chord reaches its peak excess, the remaining control margin $\eps-D_\Pcal(x)$ shrinks toward zero.

\subsection{Exact Analytical Benchmark}
To make the cross-segment schedule reuse mechanism transparent, consider the canonical quadratic benchmark on $X=Y=[0,1]$:
\begin{equation}\label{eq:quad_model}
  F(x)=L(x)+ax^2, \qquad f(x,y)=F(x)-b(x-y)^2,
\end{equation}
where $L(x)\ge b$ is affine and $b>a>0$ (so $F$ is strictly convex while each $f(\cdot,y)$ is strictly concave). Standalone optima are $e_k=a/(4k^2)$ and $d_m=b/(4m^2)$.

\begin{theorem}[Exact Joint Error for Quadratic Benchmark]
\label{thm:quad}
Let $\rho=\sqrt{a/b}\in(0,1)$, $\gamma=\artanh\rho$, and $t_j=\tanh(j\gamma)$. Writing $m=nk+d$ with integers $n\ge 0$ and $0\le d<k$, the exact joint error allowing arbitrary cross-segment schedule reuse is
\begin{equation}\label{eq:quad_exact}
  e_{k,m} = \frac{a}{4\bigl[(k-d)t_n + d\,t_{n+1}\bigr]^2}.
\end{equation}
\end{theorem}

\begin{IEEEproof}[Proof Sketch]
At candidate error $E>0$ and $r_0=\sqrt{E/b}$,~\eqref{eq:pointwise} on a segment with center $c$ and half-width $h$ reduces to $(x-y)^2+\rho^2[h^2-(x-c)^2]\le r_0^2$. Setting $v=\rho h/r_0<1$, $z=\rho(x-c)/r_0=\sqrt{1-v^2}\sinh u$, and $\Phi(p)=\arsinh(p\cosh\gamma/\sqrt{1-v^2})$ transforms feasibility into $|\Phi(p)-u|\le\gamma$, so each schedule covers a $\Phi$-width of at most $2\gamma$. Assigning nearest-schedule indices consistently at segment breakpoints cancels boundary overlaps when summing across all $k$ segments, yielding $\sum_{i=1}^k(j_i+d_{0,i})\le m$ and $v_i\le\mathcal{T}(j_i+d_{0,i})$, where $\mathcal{T}$ is the concave piecewise-linear interpolation of $(j,t_j)$. Jensen's inequality gives $\sqrt{a}/(2\sqrt{E})=\sum_i v_i\le k\mathcal{T}(m/k)=(k-d)t_n+dt_{n+1}$. Conversely, partitioning $[0,1]$ into $d$ segments of half-width $r_0 t_{n+1}/\rho$ and $k-d$ segments of half-width $r_0 t_n/\rho$ with uniform $\Phi$-spacing attains~\eqref{eq:quad_exact}.
\end{IEEEproof}

For example, with $a=1$, $b=16/9$, $\eps=0.03$, standalone minima are $\fk=3$ and $\mu=4$, yet~\eqref{eq:quad_exact} gives $e_{3,4}\approx 0.04131$, $e_{3,6}\approx 0.03014>0.03$, and $e_{3,7}\approx 0.02944\le 0.03$, while $e_{4,4}=1/36\approx 0.02778$. Thus $(3,7)$ and $(4,4)$ are the Pareto-minimal pairs. Moreover, fixing $k$ and using $1-\tanh(j\gamma)\sim 2e^{-2j\gamma}$ immediately yields $\fm_k(e_k+\Delta)=\frac{k}{2\gamma}\log(e_k/\Delta)+O(1)$.

\subsection{Critical Logarithmic Law at Fixed Segment Count}
We now generalize this divergence to arbitrary smooth electro-thermal boundaries (such as~\eqref{eq:twozone}). Suppose $F\in C^1(X)$ admits an optimal $k$-piece curve $h_*$ with error $E=e_k<\min_X F$, knots $l\le a_0<a_1<\dots<a_k\le r$, and unique interior tangency (zero-slack contact) points $c_i\in(a_{i-1},a_i)$ where $B_i(c_i)-F(c_i)=E$ and adjacent chord slopes strictly separate: $s_i<F'(a_i)<s_{i+1}$. (By standard equioscillation~\cite{gavrilovic1975}, this holds automatically whenever $F$ is strictly convex and $C^1$.)

\begin{theorem}[Fixed-$k$ Critical Logarithmic Law]
\label{thm:critical}
Under the non-degenerate $k$-piece contact structure above, suppose $Y\subset\R^p$ is compact, each contact $c_i$ has a unique interior optimal schedule $y_i\in Y$ (all $y_i$ distinct), $f$ is $C^3$ near $(c_i,y_i)$ with $f_{yy}(c_i,y_i)\prec 0$, and $F''(c_i)>0>f_{xx}(c_i,y_i)$. Define the curvature ratio and logarithmic coefficient
\begin{align}\label{eq:Clog}
  \rho_i &= \sqrt{\frac{F''(c_i)}{F''(c_i)-f_{xx}(c_i,y_i)}}\in(0,1), \nonumber\\
  C &= \sum_{i=1}^k \left(\log\frac{1+\rho_i}{1-\rho_i}\right)^{\!-1}.
\end{align}
Then $\fm_k(E)=\infty$, and for any fixed power scale $P_0>0$, as $\Delta\downarrow 0$ and $m\to\infty$,
\begin{align}\label{eq:loglaw}
  \fm_k(E+\Delta) &= C\log(P_0/\Delta) + O(1), \nonumber\\
  e_{k,m} - E &= \Theta\bigl(P_0 e^{-m/C}\bigr).
\end{align}
\end{theorem}

\begin{IEEEproof}[Proof Sketch]
At $\Delta=0$, any optimal schedule at $c_i$ satisfies $f_x(c_i,y_i)=F'(c_i)=s_i$ but bends strictly below $h_*$ because $f_{xx}(c_i,y_i)<0$; non-optimal schedules are excluded on a uniform neighborhood by compactness, so $\fm_k(E)=\infty$. For small $\Delta>0$, implicit differentiation of the chord-excess map $G_i(p,q)=C_{pq}F(c_i)-F(c_i)$ forces every feasible $k$-piece curve to have knots $u_i=a_i+O(\Delta)$ and lower bound $h(x)\ge h_*(x)-C_0\Delta$ near each $c_i$. Expanding $F-h_*=a_i s^2+O(|s|^3)$ and $F-f=\frac{1}{2}\|u-v_i s\|_{H_i}^2+O((|s|+\|u\|)^3)$ around $s=x-c_i$ with $H_i=-f_{yy}(c_i,y_i)$ and $F''(c_i)=f_{xx}(c_i,y_i)+\|v_i\|_{H_i}^2$ shows that any single schedule covering a point at scale $|s|\gg\sqrt{\Delta}$ spans a radial distance ratio of at most $(1+\rho_i)/(1-\rho_i)$ on either side of $c_i$. Summing logarithmic shells from $|s|\sim\sqrt{\Delta}$ to $O(1)$ on both sides of each $c_i$ produces the exact leading constant $C$ in~\eqref{eq:Clog}--\eqref{eq:loglaw}, while placing schedules at geometric spacing around each $c_i$ on $h_*-\Delta$ matches the upper bound up to $O(1)$.
\end{IEEEproof}

\subsection{Asymptotic Precision Scaling and Asymmetric Cost}
In practical grid operation, tightening the reporting tolerance $\eps\downarrow 0$ increases both $\fk(\eps)$ and $\mu(\eps)$ simultaneously. Does the conflict vanish when $k$ grows with $\eps$? Theorem~\ref{thm:scaling} proves that it does not---and reveals a striking asymmetry between prioritizing $k$ versus prioritizing $m$.

\begin{theorem}[Asymptotic Curve--Schedule Scaling Law]
\label{thm:scaling}
Let $X=[l,r]$, $\min_X F>0$, $F\in C^3(X)$, and $f_y(\cdot)=f(\cdot,y)\in C^2(X)$ satisfy uniform curvature bounds
\begin{equation}\label{eq:unif_curv}
  0 < a \le F''(x) \le A,\quad 0 < b \le -f_y''(x) \le B,
\end{equation}
for all $x\in X$ and $y\in Y$.
Then for sufficiently small $\eps>0$, $\fk(\eps)\asymp\mu(\eps)\asymp \eps^{-1/2}$, and for every $\fk\le k\le 2\fk$ with $\eps>e_k$,
\begin{equation}\label{eq:scaling_gen}
  \frac{\fm_k(\eps)}{\mu(\eps)} \asymp 1 + \log\frac{\eps}{\eps - e_k}.
\end{equation}
In particular, there exists $c>0$ independent of $\eps$ and $r$ such that
\begin{equation}\label{eq:scaling_main}
  \frac{\fm_{\fk}(\eps)}{\mu(\eps)} \ge c\log\fk, \qquad
  \frac{\fm_{\fk+r}(\eps)}{\mu(\eps)} \asymp 1 + \log\frac{\fk}{r} \quad (1\le r\le \fk).
\end{equation}
Conversely, if in addition each $x$ has a unique interior $y_*(x)$ with $f\in C^3$ and $f_{yy}\prec 0$ near the graph of $y_*$, letting $H(x)=F''(x)-f_{xx}(x,y_*(x))$, $L_F=\int_X\sqrt{F''}\,\dd x$, and $L_H=\int_X\sqrt{H}\,\dd x$, then as $\eps\downarrow 0$,
\begin{equation}\label{eq:reverse_law}
  \fk = \frac{L_F}{\sqrt{8\eps}}+O(1), \quad
  \mu = \frac{L_H}{\sqrt{8\eps}}+O(1), \quad
  0\le \mu - K_\mu = O(1),
\end{equation}
so prioritizing minimal schedules incurs only a bounded ratio $K_\mu/\fk \to L_H/L_F > 1$.
\end{theorem}

\begin{IEEEproof}[Proof Sketch]
Write $W(p,q)=\max_{[p,q]}(C_{pq}F-F)$ and $D(p,q)=\sqrt{W(p,q)}$. By differentiating $D(p,q)$ along a linear homotopy between any two $k$-piece partitions $u,v$, one obtains uniformly bounded positive weights $1\le w_i\le C$ such that $\sum_{i=1}^k w_i[D(u_{i-1},u_i)-D(v_{i-1},v_i)]=0$ (weighted square-root chord identity). Comparing any feasible $k$-piece partition (with segment slacks $d_i=\eps-W_i\ge 0$) against the equioscillating $k$-piece partition gives the total slack budget $\sum_{i=1}^k d_i \le C_3 k(\eps-e_k)$, and comparing $j$ vs.\ $j+1$ pieces gives $e_j-e_{j+1}\asymp j^{-3}$, hence $(\eps-e_{\fk+r})/\eps\asymp r/\fk$. On each segment with $d_i\le\eps/2$, local curvature bounds~\eqref{eq:unif_curv} restrict each schedule to a geometric distance ratio $Q=(1+\rho_0)/(1-\rho_0)$ around the chord-excess peak $c_i$, requiring at least $c_1\log(\eps/d_i)-C_6$ schedules per segment; since any schedule spans length $O(\sqrt{\eps})$, it overlaps at most $O(1)$ segments. Applying Jensen's inequality to $-\log$ yields the lower bound in~\eqref{eq:scaling_gen}; dyadic refinement around each $c_i$ on the equioscillating partition gives the matching upper bound, proving~\eqref{eq:scaling_gen}--\eqref{eq:scaling_main}. For~\eqref{eq:reverse_law}, on each standalone optimal schedule interval $[p,q]$ of $S$ ($|S|=\mu$), convexity of $F-\eps$ and concavity of $f_y$ permit a single chord connecting the interval endpoints, giving $K_\mu\le\mu$. Conversely, the Lipschitz curvature condition $|(F-f_y)''-H|\le C\sqrt{F-f_y}$ forces each schedule to cover weighted length at most $\sqrt{8\eps}+O(\eps)$ in $\sqrt{H}\,\dd x$; any segment spanning more than one schedule interior must stay above $F-\eps$ while staying below the concave envelope, forcing nearly one breakpoint per schedule and hence $\mu-K_\mu=O(1)$.
\end{IEEEproof}

\begin{remark}[Applicability to Electro-Thermal Systems]
On any closed sub-window where the two-zone optimal handover~\eqref{eq:ystar} stays strictly inside $(A,D)$ and $F''>0$, excising a small neighborhood of $y=A$ leaves $F$ unchanged while guaranteeing $-P_y''(z)=Rs(y-A)(-g''(z))\in[b,B]$ uniformly. Thus Theorem~\ref{thm:scaling} applies directly to rebound-constrained electro-thermal loads.
\end{remark}

\section{Numerical Verification on Electro-Thermal Heating Stations}
\label{sec:cases}

We verify the theoretical results on a two-zone heat-pump station sharing transformer rebound capacity $R=1\text{ kW}$, with response window $T\in[30,90]\text{ min}$ and recovery deadline $H=120\text{ min}$. In hours, the slow and fast zones have thermal decay rates $\alpha_1=\ln 2\approx 0.693\text{ h}^{-1}$ ($\tau_{c,1}\approx 86.6\text{ min}$) and $\alpha_2=2\ln 2\approx 1.386\text{ h}^{-1}$ ($\tau_{c,2}\approx 43.3\text{ min}$), i.e., $q=2$, with COP ratios $s=1/(4-2\sqrt{2})\approx 0.8536$ and $f=3/8=0.375$, and non-binding per-zone caps ($4\text{ kW}$, $4\text{ kW}\cdot\text{h}$). In the fast-zone coordinate $z=(4^T-1)^{-1}\in[1/7,1]$, $A=2\sqrt{2}$ (for fixed recovery start $b=90\text{ min}$) and $D=4$. All critical values, joint bounds, and discrete-clock counts below are certified via interval arithmetic and verified by $8{,}084$ forward thermal trajectory replays (terminal deficit $<10^{-15}\text{ kW}\cdot\text{h}$).

\subsection{Case A: Rebound-Induced Local Convexity and Chord Overstatement}
\begin{figure}[!t]
\centering
\includegraphics[width=0.95\columnwidth]{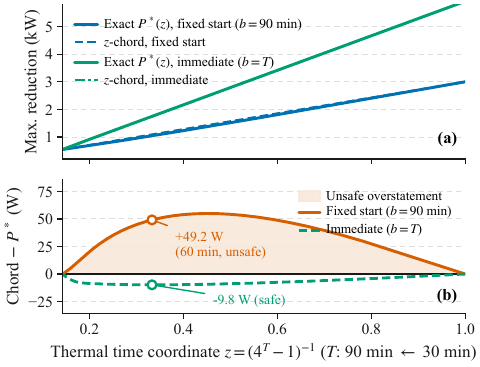}
\caption{Two-zone heterogeneous heat-pump station ($T\in[30,90]\text{ min}$, $R=1\text{ kW}$). (a) Exact boundary $P^*(z)$ versus $z$-chord connecting $30$ and $90\text{ min}$. (b) Chord deviation ($\text{chord}-P^*$): under fixed recovery start ($b=90\text{ min}$), rebound competition induces local convexity and $+49.2\text{ W}$ unsafe overstatement at $60\text{ min}$, whereas immediate recovery ($b=T$) remains conservative ($-9.8\text{ W}$).}
\label{fig:nonconcavity}
\end{figure}

Fig.~\ref{fig:nonconcavity} compares the exact boundary $P^*(z)$ and the single $z$-chord connecting the $30\text{ min}$ ($z=1$) and $90\text{ min}$ ($z=1/7$) endpoints under two recovery rules:
\begin{itemize}
\item \textbf{Fixed recovery start ($b=90\text{ min}$):} Here $s/f\approx 2.276 < 2A\approx 5.657$, satisfying Proposition~\ref{prop:convexity}. The boundary is concave on $[1/7,z_D]$ ($z_D\approx 0.1878$), strictly convex on $(z_D,z_A)$ ($z_A\approx 0.8291$), and affine on $[z_A,1]$. At $T=60\text{ min}$ ($z=1/3$), $P^*=1.0429\text{ kW}$, whereas the $z$-chord reports $1.0921\text{ kW}$---an \emph{unsafe overstatement of $+49.2\text{ W}$} ($4.7\%$).
\item \textbf{Immediate recovery ($b=T$):} Allowing recovery as soon as curtailment ends raises capability at $60\text{ min}$ to $P^*=1.7500\text{ kW}$ and reverses the chord deviation to \emph{$-9.8\text{ W}$ (conservative/safe)}.
\end{itemize}
This confirms that identical thermal hardware can exhibit opposite interpolation safety under different feeder rebound rules. Moreover, if both curtailment and recovery allocations are re-optimized freely across sub-intervals under $b=90\text{ min}$, the $60\text{ min}$ midpoint becomes slightly conservative while $45\text{ min}$ still overstates $P^*$---meaning single-midpoint engineering checks can miss infeasibility.

\subsection{Case B: Three-Piece Critical Limit and Logarithmic Decay}
Under fixed recovery start $b=90\text{ min}$ across $T\in[30,90]\text{ min}$, solving the equioscillation system yields the exact 3-piece standalone error
\[
  e_3 = 5.44082708\text{ W},
\]
with three zero-slack contact durations at $T=72.28$, $53.38$, and $37.61\text{ min}$ (optimal handover times $114.67$, $101.93$, and $92.03\text{ min}$) and theoretical logarithmic coefficient $C=1.013006$ from~\eqref{eq:Clog}.

\begin{figure*}[!t]
\centering
\includegraphics[width=\textwidth]{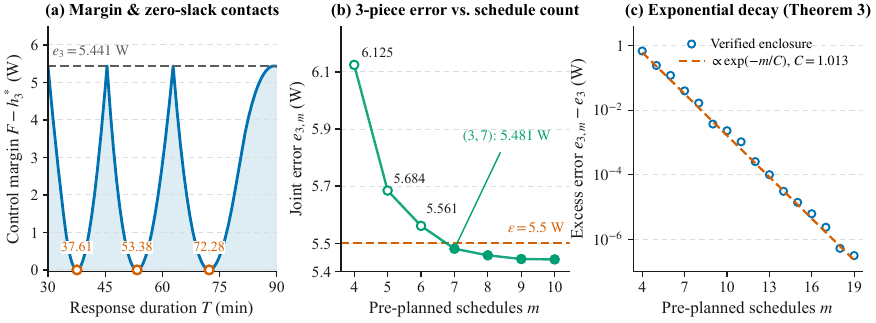}
\caption{Certified 3-piece joint frontier on the two-zone heating station ($b=90\text{ min}$, $T\in[30,90]\text{ min}$). (a) Remaining control margin $F-h_3^*$ vanishes at three tangency durations ($37.61$, $53.38$, and $72.28\text{ min}$). (b) Joint error $e_{3,m}$ for $m=4,\dots,10$: at $\eps=5.5\text{ W}$, $(3,6)$ is infeasible ($5.561\text{ W}$) while $(3,7)$ achieves $5.481\text{ W}$. (c) Excess error $e_{3,m}-e_3$ on a logarithmic scale tracks the theoretical exponential law $\propto \exp(-m/C)$ with $C=1.013$ from Theorem~\ref{thm:critical}.}
\label{fig:frontier}
\end{figure*}

Fig.~\ref{fig:frontier}(a) displays the remaining control margin $F(T)-h_3^*(T)$, which drops to zero at all three contacts. Under an under-reporting tolerance of $\eps=5.5\text{ W}$, standalone minima are $\fk=3$ segments and $\mu=4$ schedules. However, as shown in Fig.~\ref{fig:frontier}(b) and Table~\ref{tab:frontier}, enforcing $k=3$ segments makes $m=4,5,6$ all infeasible ($e_{3,6}\ge 5.5608\text{ W}>5.5\text{ W}$); at least $m=7$ pre-planned schedules are required ($e_{3,7}\le 5.4807\text{ W}$). Relaxing the DSO offer by just one segment to $k=4$ immediately restores the standalone minimum $m=4$ ($e_{4,4}\le 4.2652\text{ W}$). Fig.~\ref{fig:frontier}(c) verifies Theorem~\ref{thm:critical}: the certified excess error $e_{3,m}-e_3$ for $m=4,\dots,19$ decays over six orders of magnitude in tight agreement with the analytical slope $\exp(-m/C)$ ($C=1.013$).

\begin{table}[!t]
\centering
\caption{Certified 3-Piece Joint Error $e_{3,m}$ vs.\ Pre-Planned Schedule Count $m$ ($e_3=5.440827\text{ W}$, $\eps=5.5\text{ W}$)}
\label{tab:frontier}
\setlength{\tabcolsep}{4.2pt}
\begin{tabular}{cccc}
\toprule
$m$ & Lower bound (W) & Upper bound (W) & Feasible ($\le 5.5\text{ W}$)? \\
\midrule
4 & 6.124597 & 6.124597 & No \\
5 & 5.684394 & 5.684395 & No \\
6 & 5.560761 & 5.560761 & No \\
\textbf{7} & \textbf{5.480682} & \textbf{5.480682} & \textbf{Yes} \\
8 & 5.457572 & 5.457572 & Yes \\
10 & 5.443154 & 5.443154 & Yes \\
14 & 5.440858 & 5.440858 & Yes \\
19 & 5.440827 & 5.440827 & Yes \\
\bottomrule
\end{tabular}
\end{table}

\subsection{Case C: Asymptotic Scaling and Discrete Control Clocks}
\begin{figure}[!t]
\centering
\includegraphics[width=0.95\columnwidth]{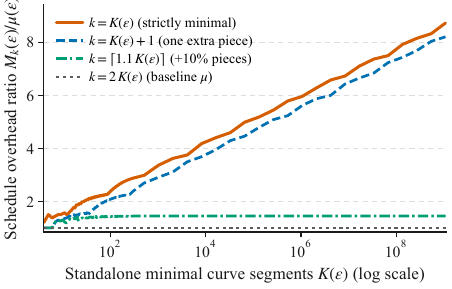}
\caption{Verification of Theorem~\ref{thm:scaling} across tolerances up to $\fk(\eps)=2^{30}$. Strictly minimal segments ($k=\fk$) and fixed additive slack ($k=\fk+1$) incur unbounded logarithmic schedule overhead, whereas a $+10\%$ proportional segment margin ($k=\lceil 1.1\fk\rceil$) bounds $\fm_k/\mu$ at $1.45\times$ uniformly.}
\label{fig:scaling}
\end{figure}

To visualize Theorem~\ref{thm:scaling} over an extreme precision range, Fig.~\ref{fig:scaling} plots the schedule overhead ratio $\fm_k(\eps)/\mu(\eps)$ for the analytical quadratic benchmark ($\rho=3/4$) as standalone segments $\fk(\eps)$ grow up to $2^{30}$:
\begin{itemize}
\item Enforcing strictly minimal segments ($k=\fk$) or adding only a fixed constant ($k=\fk+1$) drives $\fm_k/\mu$ upward logarithmically without bound (reaching $8.72\times$ and $8.20\times$ at $\fk=2^{30}$).
\item Allowing a modest \emph{proportional} segment margin ($k=\lceil 1.1\,\fk\rceil$, i.e., $+10\%$ segments) caps the schedule ratio at a flat constant ($1.45\times$) across all tolerances, while $k=2\fk$ recovers $1.00\times$.
\end{itemize}
Similarly, on the interior convex sub-window $z\in[1/4,3/4]$ ($T\in[36.67,69.66]\text{ min}$) of the two-zone heating station, numerical integration of~\eqref{eq:reverse_law} yields $L_F\approx 0.40545$, $L_H\approx 0.45041$, and asymptotic segment-to-minimum ratio $K_\mu/\fk\to L_H/L_F\approx 1.111$: granting roughly $11.1\%$ extra curve segments eliminates the entire schedule-count explosion as $\eps\downarrow 0$.

Finally, real building energy management systems dispatch heat pumps on discrete control clocks (e.g., 1--15~min steps). Table~\ref{tab:clock} compares two recovery-slot rules on $[90,120]\text{ min}$ at tolerance $\eps=5.5\text{ W}$: (i) \emph{exclusive slots}, where only one zone recovers in each clock step, and (ii) \emph{proportional sharing}, where zones may split $R$ within a slot. At 1--2~min clocks, both rules yield \emph{pointwise identical} exact power--duration boundaries $P^*(T,R)$ (maximal gap from continuous time $\le 0.081\text{ W}$ at $1\text{ min}$) and identical standalone minima ($\fk=3$, $\mu=4$). Yet enforcing $k=3$ segments requires \textbf{9 schedules} under exclusive slots versus \textbf{8 schedules} under proportional sharing---proving that internal control architecture alters joint complexity even when the external boundary is unchanged.

\begin{table}[!t]
\centering
\caption{Discrete Control Clock Comparison on $T\in[30,90]\text{ min}$ ($\eps=5.5\text{ W}$): Exclusive Slots vs.\ Proportional Sharing}
\label{tab:clock}
\setlength{\tabcolsep}{4.3pt}
\begin{tabular}{cccccccc}
\toprule
Clock & Discret. & \multicolumn{3}{c}{Exclusive Slots} & \multicolumn{3}{c}{Proportional Sharing} \\
\cmidrule(lr){3-5}\cmidrule(lr){6-8}
(min) & loss (W) & $\fk$ & $\mu$ & $\fm_{\fk}$ & $\fk$ & $\mu$ & $\fm_{\fk}$ \\
\midrule
15 & 13.700 & 3 & 3 & 3 & 3 & 3 & 3 \\
10 & 6.690  & 4 & 4 & 4 & 4 & 4 & 4 \\
6  & 2.612  & 4 & 6 & 6 & 4 & 4 & 4 \\
5  & 1.853  & 4 & 5 & 5 & 4 & 4 & 4 \\
3  & 0.697  & 4 & 5 & 5 & 4 & 4 & 4 \\
2  & 0.317  & 3 & 4 & \textbf{9} & 3 & 4 & \textbf{8} \\
1  & 0.081  & 3 & 4 & \textbf{9} & 3 & 4 & \textbf{8} \\
\bottomrule
\end{tabular}
\end{table}

\subsection{Implications for Distribution Grid--Aggregator Interfaces}
The above results yield three direct design guidelines:
\begin{enumerate}
\item \emph{Coordinate selection matters:} Reporting heating-load envelopes in $w_\alpha(s)$ rather than physical duration $T$ turns homogeneous first-order boundaries concave and enables $O(1)$ safe trajectory disaggregation (Propositions~\ref{prop:concave}--\ref{prop:blend}).
\item \emph{Avoid extreme DSO segment compression:} Pushing piecewise offers down to the absolute minimum $\fk(\eps)$ near rebound-induced convex regions triggers logarithmic schedule inflation at the aggregator; reserving a modest $10$--$15\%$ segment buffer eliminates this penalty (Theorem~\ref{thm:scaling}).
\item \emph{Co-design offers and control granularity:} Because identical external boundaries can entail different internal schedule counts (Table~\ref{tab:clock}), aggregators should expose whether fractional rebound sharing is supported before committing to tight segment caps.
\end{enumerate}

\section{Conclusion and Scope}
\label{sec:conclusion}

This paper bridged one-sided power--duration approximation theory and rebound-constrained electro-thermal load aggregation. We demonstrated why lumped virtual storage summaries fail under shared transformer rebound limits, established local concavity and closed-form safe trajectory disaggregation in the thermal-dissipation coordinate $w_\alpha(s)$ for homogeneous zones, and proved that heterogeneous thermal decay rates competing for recovery capacity bend the boundary into local convexity. Under a unified under-reporting tolerance, we derived exact pointwise budget identities, a fixed-segment logarithmic divergence law, and an asymmetric precision-scaling law quantifying the fundamental trade-off between external curve segments and internal pre-planned schedules.

The present study focuses on first-order thermal dynamics, deterministic offline pre-planned schedules, and non-binding per-zone power limits in the heterogeneous analysis. Extending these geometric and complexity laws to multi-node building envelopes (air--wall dynamics), district heating transport delays, discrete minimum on/off heat-pump switching jumps, thermal storage handover buffering, and decentralized multi-zone rebound coordination remains an active direction of our ongoing research.

\end{document}